\documentclass[11pt,a4paper,reqno]{amsart}
\usepackage[T1]{fontenc}
\usepackage{lmodern}
\usepackage{amssymb,mathtools}
\usepackage[textwidth=157mm,textheight=239mm,headheight=14pt,headsep=7mm,centering]{geometry}
\usepackage{microtype}
\usepackage{xcolor}
\definecolor{linkblue}{HTML}{155375}
\usepackage[unicode,bookmarksnumbered,colorlinks,linkcolor=linkblue,citecolor=linkblue,urlcolor=linkblue]{hyperref}
\usepackage{orcidlink}
\hypersetup{
  pdftitle={Nonexistence of pure 2-solitons for the quartic generalized Korteweg--de Vries equation},
  pdfauthor={Bin Liu, Bo Yang},
  pdfsubject={Quartic generalized Korteweg--de Vries equation}
}
\DeclareRobustCommand{\authorid}[1]{\texorpdfstring{\raisebox{.62ex}{\large\orcidlink{#1}}}{}}
\newcommand{\authoremail}[1]{\href{mailto:#1}{\nolinkurl{#1}}}
\allowdisplaybreaks[2]
\numberwithin{equation}{section}

\newtheorem{theorem}{Theorem}[section]
\newtheorem{proposition}[theorem]{Proposition}
\newtheorem{lemma}[theorem]{Lemma}
\newtheorem{corollary}[theorem]{Corollary}
\theoremstyle{remark}
\newtheorem{remark}[theorem]{Remark}

\newcommand{\R}{\mathbb{R}}
\newcommand{\re}{\operatorname{Re}}
\newcommand{\doi}[2]{\href{https://doi.org/#1}{#2}}

\title[Pure 2-solitons for the quartic gKdV equation]{Nonexistence of pure 2-solitons for the quartic\\ generalized Korteweg--de Vries equation}
\author[Bin Liu]{Bin Liu}
\author[Bo Yang]{Bo Yang\authorid{0009-0000-1561-883X}$^*$}
\address{School of Mathematics and Statistics, Hubei Key Laboratory of Engineering Modeling and Scientific Computing, Huazhong University of Science and Technology, Wuhan 430074, Hubei, P.R. China}
\email[Bin Liu]{\authoremail{binliu@mail.hust.edu.cn}}
\email[Bo Yang]{\authoremail{boyang_0717@hust.edu.cn}}
\thanks{$^*$Corresponding author.}
\date{}
\subjclass[2020]{Primary 35Q53, 35C08. Secondary 35B40, 35B35, 37K40}
\keywords{Quartic generalized Korteweg--de Vries equation, pure 2-soliton, inelastic collision, spatial Laplace transform, linearized soliton operator}

\begin{document}
\begin{abstract}
The quartic generalized Korteweg--de Vries equation is
\[
 \partial_t u+\partial_x(\partial_x^2 u+u^4)=0,\qquad t,x\in\R.
\]
For $0<c_2<c_1$, an outgoing 2-soliton is a solution satisfying
\[
 \lim_{t\to+\infty}
 \left\|u(t)-Q_{c_1}(\cdot-c_1t-\Delta_1)
              -Q_{c_2}(\cdot-c_2t-\Delta_2)\right\|_{H^1}=0
\]
for some $\Delta_1,\Delta_2\in\R$, where $Q_c(x-ct)$ is the
solitary wave of speed $c$. A pure 2-soliton has a two-soliton
asymptote of this form in both time directions.

Martel and Merle [\emph{Ann.\ of Math.\ (2)} \textbf{174} (2011),
757--857] proved that the collision of two solitons with sufficiently
small incoming speed ratio is inelastic. The fast soliton gains speed,
the slow soliton loses speed, and a nonzero remainder persists in
$H^1$ after the collision.

Martel and Merle [\emph{Int.\ Math.\ Res.\ Not.\ IMRN} \textbf{2015},
no.~3, 688--739] ruled out pure 2-solitons for
$\frac34 c_1<c_2<c_1$ and conjectured their nonexistence for every
$0<c_2<c_1$. We prove this conjecture. In fact, no outgoing
2-soliton is an ingoing $N$-soliton for any $N\ge1$. When
$c_2/c_1<1/3$, the interaction term used in the far-field
comparison decays faster than the tail of the slow soliton.
Assuming purity, we subtract the ingoing slow soliton and use
a spatial Laplace transform to isolate the first interaction by
its decay rate in time. Purity forces the corresponding coefficient
to vanish. A symmetry between the decay exponents and a comparison
of Taylor coefficients in the linearized equation show that this
coefficient is nonzero for every speed ratio.
\end{abstract}
\maketitle

\section{Introduction}

We consider the quartic generalized Korteweg--de Vries (gKdV)
equation
\begin{equation}\label{eq:gkdv}
 \partial_t u+\partial_x(\partial_x^2 u+u^4)=0,\qquad t,x\in\R.
\end{equation}
The Cauchy problem for \eqref{eq:gkdv} is globally well-posed in the
energy space $H^1(\R)$ \cite{KPV}, and $H^1(\R)$ solutions preserve the
mass and energy,
\begin{align}
 M(u(t)) &= \int u^2(t)=M(u(0)), \label{eq:mass}\\
 E(u(t)) &= \frac{1}{2}\int (\partial_x u)^2(t)-\frac{1}{5}\int u^5(t)
           = E(u(0)). \label{eq:energy}
\end{align}
Equation \eqref{eq:gkdv} is invariant under space-time translations,
under the scaling transformation
$u(t,x)\mapsto\lambda^{\frac{1}{3}}u(\lambda^{\frac{3}{2}}t,\lambda^{\frac{1}{2}}x)$
($\lambda>0$), and under the reflection $u(t,x)\mapsto u(-t,-x)$.

Solitary waves of \eqref{eq:gkdv} are given explicitly by
$R_{c,\Delta}(t,x)=Q_c(x-ct-\Delta)$ for any speed $c>0$ and position
parameter $\Delta\in\R$, where
\begin{equation}\label{eq:Q}
 Q_c(x)=c^{\frac{1}{3}}Q(\sqrt{c}\,x),\qquad
 Q''+Q^4=Q,\qquad
 Q(x)=\left(\frac{5}{2\cosh^2(\frac{3}{2}x)}\right)^{\frac{1}{3}}.
\end{equation}
For any ordered speeds $0<c_N<\cdots<c_1$ and any position parameters
$\Delta_1,\ldots,\Delta_N\in\R$, Martel \cite{Martel} proved that there
exists a unique \emph{outgoing $N$-soliton} $u\in C(\R,H^1(\R))$ solving
\eqref{eq:gkdv} and satisfying
\[
 \lim_{t\to+\infty}
 \left\|u(t)-\sum_{j=1}^N Q_{c_j}(\cdot-c_j t-\Delta_j)\right\|_{H^1}=0,
\]
using the stability theory of Martel, Merle and Tsai \cite{MMT}. Moreover,
$u(t)$ belongs to $\bigcap_{m\ge 1}H^m(\R)$, and there exists $\gamma>0$
such that for every $m\ge 0$ and $t>0$,
\begin{equation}\label{eq:exp-conv}
 \left\|u(t)-\sum_{j=1}^N Q_{c_j}(\cdot-c_j t-\Delta_j)\right\|_{H^m}
 \le C_m e^{-\gamma t}.
\end{equation}
We define an \emph{ingoing $N^-$-soliton} by the analogous limit
as $t\to-\infty$, with speeds $0<c_{N^-}^-<\cdots<c_1^-$ and
positions $\Delta_j^-$. By space-time reflection, the same existence,
uniqueness and convergence statements hold in this direction.

\subsection{The conjecture of Martel and Merle}
Can an ingoing 2-soliton of \eqref{eq:gkdv} also be an outgoing
2-soliton? We call such a solution a
\emph{pure 2-soliton}. The speeds and positions in the two limits
are allowed to differ.

For the Korteweg--de Vries (KdV) and modified KdV (mKdV) equations,
obtained by replacing $u^4$ in \eqref{eq:gkdv} by $u^2$ and $u^3$,
respectively, the explicit multi-soliton solutions preserve the number
and speeds of the solitons through the collision \cite{Hirota,Miura}.
For \eqref{eq:gkdv}, Martel and Merle \cite{MM11a} proved that when
$0<c_2\ll c_1$, the collision of two ingoing solitons is inelastic.
The faster soliton gains speed, the slower one loses speed, and the
remainder does not tend to zero in $H^1(\R)$ as $t\to+\infty$. They
also proved inelasticity for nearly equal speeds in \cite{MM11b}.
Both arguments follow the solution through the collision using a
small parameter whose admissible size is not explicit.

Martel and Merle \cite{MM} subsequently compared the decay on the
right imposed by the ingoing asymptotics with a lower bound coming
from the interaction of the outgoing solitons. They proved that an
outgoing $N$-soliton, $N\ge2$, cannot be an ingoing multi-soliton if
\[
 \sum_{j=2}^N(1-c_j/c_1)^2<\frac1{16}.
\]
For two solitons this condition is $3/4<c_2/c_1<1$. In the same
paper they formulated the following conjecture. We use the numbering
of the preprint arXiv:1409.7876 for references to \cite{MM}.

\smallskip
\noindent\textbf{Conjecture (Martel and Merle \cite{MM}).}
For every $0<c_2<c_1$, the ingoing 2-solitons of \eqref{eq:gkdv}
with speeds $c_1,c_2$ are not pure 2-solitons.

\smallskip
The purpose of this paper is to prove this conjecture. By the
symmetry $u(t,x)\mapsto u(-t,-x)$, we may prescribe the outgoing
solitons.

\begin{theorem}\label{thm:main}
Let $0<c_2<c_1$ and $\Delta_1,\Delta_2\in\R$. Let $u(t)$ be the unique
outgoing 2-soliton of \eqref{eq:gkdv} satisfying
\begin{equation}\label{eq:thm-outgoing}
 \lim_{t\to+\infty}\left\|u(t)-Q_{c_1}(\cdot-c_1 t-\Delta_1)
 -Q_{c_2}(\cdot-c_2 t-\Delta_2)\right\|_{H^1}=0.
\end{equation}
Then $u(t)$ is not an ingoing 2-soliton as $t\to-\infty$. In particular,
for every $0<c_2<c_1$, there exists no pure 2-soliton of \eqref{eq:gkdv}
with speeds $c_1,c_2$ at $+\infty$ or at $-\infty$.
\end{theorem}

Combining Theorem~\ref{thm:main} with the rigidity of the speeds
\cite[Proposition~2.2]{MM}, we can also rule out any number of
ingoing solitons.

\begin{corollary}\label{cor:multi}
Let $0<c_2<c_1$ and $\Delta_1,\Delta_2\in\R$, and let $u(t)$ be the
outgoing 2-soliton of \eqref{eq:gkdv} satisfying \eqref{eq:thm-outgoing}.
Then $u(t)$ is not an ingoing $N$-soliton for any $N\ge 1$. The same
conclusion holds with $+\infty$ and $-\infty$ interchanged.
\end{corollary}

\subsection{Main ideas of the proof}
Suppose that the solution in Theorem~\ref{thm:main} is a pure
2-soliton. By scaling we may take $c_1=1$ and $c_2=c\in(0,1)$.
Since the speeds are distinct, translations in space and time
allow us to set both outgoing positions equal to zero. Thus
\begin{equation}\label{eq:norm-plus}
 \lim_{t\to+\infty}\left\|u(t)-Q(\cdot-t)-Q_c(\cdot-ct)\right\|_{H^1}=0.
\end{equation}
By \cite[Proposition~2.2]{MM}, the ingoing speeds are also $1,c$.
Hence for some $\Delta_1^-,\Delta_-\in\R$,
\begin{equation}\label{eq:norm-minus}
 \lim_{t\to-\infty}\left\|u(t)-Q(\cdot-t-\Delta_1^-)
 -Q_c(\cdot-ct-\Delta_-)\right\|_{H^1}=0.
\end{equation}
Combining \eqref{eq:exp-conv} at both $\pm\infty$ with local persistence
of regularity yields $\sup_{t\in\R}\|u(t)\|_{H^m}<\infty$ for every
integer $m\ge 1$.

To explain the difficulty, consider the slow soliton in the frame
$y=x-t$ of the fast one. Put $s=\sqrt c$ and $\kappa_c=(10c)^{1/3}$.
By \eqref{eq:Q}, for bounded $y$ and $t\to+\infty$,
\[
 Q_c(y+(1-c)t)=\kappa_c e^{-\sigma_c t-sy}
                   +O(e^{-4\sigma_c t}),\qquad \sigma_c=s(1-c).
\]
The first interaction term in \cite{MM} is
$4\kappa_c e^{-\sigma_c t}A_c(y)$.
With $L=-\partial_y^2+1-4Q^3$, the profile $A_c\in H^3(\R)$ solves
\begin{equation}\label{eq:intro-Ac}
 (L A_c)'+\sigma_c A_c=(e^{-\sqrt{c}\,y}Q^3)'.
\end{equation}
Existence and uniqueness follow from \cite[Section~4, Claim~2(a)]{MM}.
At $+\infty$ the decay exponents of the homogeneous equation solve
\begin{equation}\label{eq:parameters}
 \omega(\lambda)=\sigma_c,\qquad
 \omega(\lambda)=\lambda-\lambda^3,\qquad \sigma_c=\sqrt c(1-c).
\end{equation}
The roots are $-\gamma_c^0$, $q=\gamma_c^{\mathrm I}$ and
$s=\gamma_c^{\mathrm{II}}$, where
\begin{equation}\label{eq:roots}
 \gamma_c^0:=\sqrt{1-\frac{3}{4}c}+\frac{1}{2}\sqrt{c},\qquad
 \gamma_c^{\mathrm{I}}:=\sqrt{1-\frac{3}{4}c}-\frac{1}{2}\sqrt{c},\qquad
 \gamma_c^{\mathrm{II}}:=\sqrt{c}.
\end{equation}
Thus $s^2+sq+q^2=1$ and $\gamma_c^0=s+q$. We write the right
asymptotics of $A_c$ as
\begin{equation}\label{eq:tail-A}
 A_c(y)=
 \begin{cases}
  a_c^{\mathrm I}e^{-qy}+a_c^{\mathrm{II}}e^{-sy}+O(e^{-2y}),
     &q\ne s,\\
  (a_c^{\mathrm I}y+a_c^{\mathrm{II}})e^{-qy}+O(e^{-2y}),
     &q=s .
 \end{cases}
\end{equation}
We justify \eqref{eq:tail-A} in Section~\ref{sec:fast}.

For $c>1/3$ we have $q<s$. If $a_c^{\mathrm I}\ne0$, the
$e^{-qy}$ term eventually dominates the slow tail. This is the
term used in the lower bound of \cite{MM}. As pointed out there,
a direct comparison encounters a difficulty when $c\le1/3$.
For $c<1/3$ we have $q>s$, so even an upper bound of order
$e^{-sy}$ is consistent with every value of $a_c^{\mathrm I}$.
At $c=1/3$ the two roots coincide and the coefficient to be
determined multiplies $ye^{-sy}$.

The ingoing condition gives more decay once we subtract the
entire ingoing slow soliton. We prove in
Lemma~\ref{lem:full-incoming-weight} that
\[
 \sup_{t\in\R}\bigl\|e^{ay}
   \bigl(u(t,t+y)-Q_c(y+(1-c)t-\Delta_-)\bigr)\bigr\|_{L^2_y}
 <\infty\qquad(0<a<1).
\]
In the slow frame $z=x-ct$, the growth rate of the linear flow
with weight $e^{az}$ is $a^3-ca$. The fast soliton moves in this
frame with speed $1-c$, and
\[
 a^3-ca<a(1-c)<1-c.
\]
The first inequality allows us to integrate a localized mass
estimate from $-\infty$. To use the second, we construct an
ingoing approximation with error $O(e^{-\beta |t|})$ for every
$\beta<1-c$. We retain the orders
$e^{-j\sigma_c|t|}$ with $j\sigma_c<1-c$. There are
$n_c=\lceil c^{-1/2}\rceil-1$ such orders. The corrections
vanish to the right of the ingoing slow soliton.

The position $\Delta_-$ is unknown. Thus, after subtraction,
the expansion at $+\infty$ still contains the difference of two
translates of the slow soliton. In particular, its first coefficient
in the fast frame, after subtracting $Q$, is
\[
 H_1(y)=4\kappa_c A_c(y)+\kappa_c(1-e^{s\Delta_-})e^{-sy}.
\]
Higher powers of $e^{-sy}$ can also interfere with a spatial
comparison. For example, when $c=1/21$, the fourth power has
exponent $4s=q$. Its time decay rate, however, is $4\sigma_c$,
while the term we seek has rate $\sigma_c$.

We separate the time rates before taking the spatial Laplace
transform. Let $U$ be a smooth cutoff of
$u(t,t+y)-Q(y)-Q_c(y+(1-c)t-\Delta_-)$ to $y>0$. The translation
$Tf(t)=f(t+1)$ multiplies $e^{-j\sigma_c t}$ by $e^{-j\sigma_c}$.
We choose a polynomial $\Pi$ equal to one at $e^{-\sigma_c}$ and
zero at $e^{-j\sigma_c}$ for $2\le j\le n_c$. Thus, with $\chi$
denoting the cutoff,
\[
 \Pi(T)U(t)=e^{-\sigma_c t}\chi H_1+O_{L^2}(e^{-\beta t})
 \qquad(t\to+\infty).
\]
The error here is unweighted. To continue the transform of
$\chi H_1$ up to $q$, we estimate the source in the equation
for this error. In the difference of the fourth powers, the
factor multiplying $U$ is cubic in functions of size
$O(e^{-\sigma_c t})$ on $y>0$. At a fixed weight $e^{ay}$ the
linear flow decays at rate $\omega(a)$. The cubic factor gives
the source a further gain in time, so the integral in
\eqref{eq:local-continuation} converges near each
$\lambda\in(0,q]$.

It follows that the transform of $\chi H_1$ is holomorphic at
$q$. When $q\ne s$ the shift contributes no pole at $q$. When
$q=s$ it contributes at most a simple pole, while $ye^{-qy}$
gives a double pole. In both cases holomorphy forces
$a_c^{\mathrm I}=0$ (Proposition~\ref{prop:purity-coefficient}).

It remains to show that $a_c^{\mathrm I}\ne0$. Martel and Merle
\cite[Lemma~4.2(iii)]{MM} proved this for $3/4\le c<1$.
We pair two solutions of the linearized equation after reflecting
one of them in $y$. The resulting identity interchanges $s$ and
$q$ and reduces the proof to $1/3\le c<1$.

If $a_c^{\mathrm I}=0$, only the $e^{-sy}$ mode remains in
$\Phi_c=e^{-sy}+4A_c$ at $+\infty$, even when $s=q$.
In the variable $z=(1+e^{3y})^{-1}$ the potential is
$4Q^3=40z(1-z)$. This gives a three-term recurrence for the
Taylor coefficients of $e^{sy}L\Phi_c$ at $z=0$. A comparison
with a binomial series gives a lower bound for the derivative with
respect to $z$ as $z\to1$. This contradicts the upper bound at
$-\infty$ that follows from \eqref{eq:intro-Ac} and $A_c\in H^3(\R)$.

Sections~\ref{sec:transfer} and~\ref{sec:fast} give the stability
estimate and the finite expansion. Section~\ref{sec:incoming-weight}
establishes the weighted estimate, and Section~\ref{sec:exterior}
derives the vanishing of the coefficient. Section~\ref{sec:nonvanishing}
proves nonvanishing and completes the proofs of
Theorem~\ref{thm:main} and Corollary~\ref{cor:multi}.

\subsection{Further questions}
For three or more outgoing solitons, it would be natural to try to
remove the restriction on the speeds in \cite{MM}. Two difficulties
already arise in the argument above. One must identify the ingoing
speeds in order to subtract the appropriate slow waves. Also, several
pairs may contribute at the same time decay rate, in which case the
transform detects the sum of their coefficients.

For $u_t+(u_{xx}+f(u))_x=0$ with $f(0)=f'(0)=0$, the dispersion
function in the frame of a soliton of speed one is still $\omega$.
A natural example is
$f(u)=u^3+\varepsilon u^5$, a perturbation of the modified KdV
equation. To treat this example, one would need to identify the speeds,
establish the weighted estimates in both time directions and
prove nonvanishing of the corresponding interaction coefficient. For results on
inelastic collisions with general nonlinearities and widely
separated speeds, see Mu\~noz \cite{Munoz10}.

\medskip
Throughout the paper, $(f,g)=\int_\R f(x)g(x)\,dx$ denotes the real
$L^2(\R)$ inner product. Constants may depend on the fixed speeds,
positions, derivative orders and weights.

\section{Stability around an approximate outgoing 2-soliton}\label{sec:transfer}

To recover the first interaction for small $c$, we will need an
approximation more accurate than the initial rate in \eqref{eq:exp-conv}.
We first show how the decay of the error in the equation determines
the rate of convergence to the outgoing 2-soliton. We adapt the
localized energy argument of \cite{MMT} and \cite[Section~5]{MM}.

With the speeds normalized to $c_1=1$ and $c_2=c\in(0,1)$ and given
position parameters $\Delta_1,\Delta_2\in\R$, we set
\[
 R_j(t,x)=Q_{c_j}(x-c_j t-\Delta_j) \quad (j=1,2),
 \qquad R=R_1+R_2.
\]

\begin{lemma}\label{lem:transfer}
Let $u(t)$ be the unique outgoing 2-soliton of \eqref{eq:gkdv} with speeds
$c_1=1$, $c_2=c$, and position parameters $\Delta_1,\Delta_2\in\R$. Suppose
that $V(t,x)$ is smooth for $t\ge T_0$ and that there exist $\delta>0$ and
$C>0$ such that for all $t\ge T_0$,
\[
 \sum_{k=0}^3\|\partial_x^k(V-R)(t)\|_{L^2\cap L^\infty}
 +\|\partial_t(V-R)(t)\|_{L^2\cap L^\infty}\le C e^{-\delta t}.
\]
Define the error term $E(V):=\partial_t V+\partial_x(\partial_x^2 V+V^4)$.
If there exists $\beta_0>0$ such that
\[
 \|E(V)(t)\|_{H^1}\le C e^{-\beta_0 t}\qquad \text{for all } t\ge T_0,
\]
then for every $0<\beta<\beta_0$, there exists $C_\beta>0$ such that
\[
 \|u(t)-V(t)\|_{H^1}\le C_\beta e^{-\beta t}\qquad \text{for all } t\ge T_0.
\]
\end{lemma}

\begin{proof}
By \eqref{eq:exp-conv} and the assumption on $V-R$, the difference
$w=u-V$ satisfies $\|w(t)\|_{H^1}\le Ce^{-h_0 t}$ for some $h_0>0$.
Fix $0<\eta<\min(h_0,\beta_0)$ and set
\[
 M_w(t)=\sup_{\tau\ge t}e^{\eta(\tau-t)}\|w(\tau)\|_{H^1}.
\]
Then $M_w(\tau)\le e^{-\eta(\tau-t)}M_w(t)$ for $\tau\ge t$.
This will allow us to integrate the estimates for the translation
parameters from $+\infty$. Below, $\rho>0$ may decrease from line to line.

\smallskip
\noindent\emph{Localized energy estimate.}
With $v_0=(1+c)/2$, let
\[
 f(t,x)=1+\tfrac12(c^{-1}-1)\bigl(1-\tanh((x-v_0t)/K)\bigr),
 \qquad g=-f_x.
\]
We have $g>0$, $f_t=v_0g$ and $|g_x|\le 2g/K$. Take $K$ large
and fixed. The transition of $f$ lies between the two solitons.
Near the center of $R_j$, $f$ converges exponentially to $c_j^{-1}$.
Since $R_{j,t}=-c_j R_j'$, exponential decay away from the two
centers and the hypothesis on $V-R$ give
\begin{equation}\label{eq:weight-V}
 \|f V_t+V_x\|_{L^\infty}+\|g V\|_{L^\infty}\le C e^{-\rho t}.
\end{equation}
Introduce the nonlinear quantities
\begin{align*}
 \mathcal{N} &=(V+w)^4-V^4, & Z &=w_{xx}+\mathcal{N},\\
 \mathcal{K} &=\mathcal{N}-4V^3 w, &
 \mathcal{D} &=\frac{1}{5}\bigl((V+w)^5-V^5\bigr)-V^4 w.
\end{align*}
Then $w$ solves $w_t=-Z_x-E(V)$, while $\partial_w\mathcal{D}=\mathcal{N}$
and $\partial_V\mathcal{D}=\mathcal{K}$. Consider the localized energy
functional
\[
 \mathcal{F}(t)=\int f\left(\frac{1}{2}w_x^2-\mathcal{D}\right)
 +\frac{1}{2}\int w^2.
\]
Using $\int w_x\mathcal N=-\int V_x\mathcal K$ and
$w_{xx}=Z-\mathcal N$, integration by parts gives
\begin{align*}
 \mathcal F'(t)
 &=\int g\left(\tfrac32 Z^2+\tfrac{v_0}2 w_x^2
     -\mathcal N Z-v_0\mathcal D\right)+\int g_x w_x Z\\
 &\quad-\int\mathcal K(f V_t+V_x)
     -\int f w_x\partial_x E(V)+\int(f\mathcal N-w)E(V).
\end{align*}
For $K$ large, the two mixed terms involving $Z$ are absorbed by
the positive terms at a cost of $C\int g\mathcal N^2$. By
\eqref{eq:weight-V}, $\|w\|_{L^\infty}\le Ce^{-h_0t}$ and the
polynomial identities above,
\[
 g(\mathcal N^2+|\mathcal D|)+|\mathcal K(f V_t+V_x)|
 \le Ce^{-\rho t}w^2.
\]
The error terms involving $E(V)$ are bounded by
$Ce^{-\beta_0 t}\|w\|_{H^1}$. Since $\mathcal F(t)\to0$ as
$t\to+\infty$, integration of this lower bound for $\mathcal F'$
gives
\begin{equation}\label{eq:rate-energy}
 \mathcal F(t)\le C e^{-\rho t}M_w(t)^2+C e^{-\beta_0 t}M_w(t).
\end{equation}

\smallskip
\noindent\emph{Projections and coercivity.}
Write $L_{c_j}=-\partial_x^2+c_j-4R_j^3$. For either
$\phi_j=R_j$ or $\phi_j=R_j'$, the equation for $w$ gives
\begin{equation}\label{eq:projections}
 \frac{d}{dt}(w,\phi_j)
 =-(w,L_{c_j}\phi_j')+(\mathcal N-4R_j^3w,\phi_j')-(E(V),\phi_j).
\end{equation}
The last two terms are bounded by
$Ce^{-\rho t}\|w\|_{H^1}+Ce^{-\beta_0t}$, since
$\|\mathcal K\|_2\le Ce^{-h_0t}\|w\|_2$ and separation gives
$\|(V^3-R_j^3)\phi_j'\|_2\le Ce^{-\rho t}$. For $\phi_j=R_j$
the first term vanishes since $L_{c_j}R_j'=0$. Integrating
from $+\infty$ gives
\begin{equation}\label{eq:rate-mass}
 |(w,R_j)|\le Ce^{-\rho t}M_w(t)+Ce^{-\beta_0t}.
\end{equation}

For large $t$ decompose
\[
 w=\widetilde w+\sum_{j=1}^2 a_j R_j',\qquad
 (\widetilde w,R_j')=0\quad(j=1,2).
\]
The Gram matrix of $R_1',R_2'$ converges to a positive diagonal
matrix, so $\sum_j|a_j|\le C\sum_j|(w,R_j')|$.

The quadratic part of $2\mathcal{F}$ is the bilinear form
\[
 \mathcal{B}_t(h,h)=\int\bigl(f h_x^2+(1-4f V^3)h^2\bigr).
\]
For large $t$, the single-soliton coercivity of $L_{c_j}$ on
$\{R_j,R_j'\}^\perp$ \cite{Weinstein,MM} gives
\begin{equation}\label{eq:B-coercive}
 \mathcal B_t(h,h)\ge k_0\|h\|_{H^1}^2
 -C\sum_{j=1}^2\bigl(|(h,R_j)|^2+|(h,R_j')|^2\bigr)
\end{equation}
for some $k_0>0$. Indeed, take a smooth partition
$\eta_0^2+\eta_1^2+\eta_2^2=1$ with $|\eta_i'|\le C/M$, where
$\eta_j$ equals one within distance $M$ of the $j$th center and
vanishes beyond $2M$ for $j=1,2$. Localization costs at most
$CM^{-2}\|h\|_2^2$. For fixed $M$, the form on $\eta_j h$
differs from $c_j^{-1}(L_{c_j}(\eta_j h),\eta_j h)$ by
$o_{t\to\infty}(1)\|h\|_{H^1}^2$. Replacing $\eta_j h$ by $h$
in the projections costs $Ce^{-kM}\|h\|_2$ for some $k>0$.
On the support of $\eta_0$, $|V|\le Ce^{-kM}$ for large $t$.
Taking $M$ large and then $t$ large proves \eqref{eq:B-coercive}.

Next, since $L_{c_j}R_j'=0$ and $f$ approaches $c_j^{-1}$ near $R_j$, we
have
\[
 \|-\partial_x(f R_j'')+(1-4fV^3)R_j'\|_{L^2}\le C e^{-\rho t}.
\]
Thus replacing $w$ by $\widetilde{w}$ in $\mathcal{B}_t$ produces an error
bounded by $C e^{-\rho t}\|w\|_{H^1}^2$. The higher-order remainder
$2\mathcal{F}(t)-\mathcal{B}_t(w,w)$ obeys the same bound since
$\|w\|_{L^\infty}\le C e^{-h_0 t}$. Moreover, $(R_i',R_j)=0$ for $i=j$ and
$|(R_i',R_j)|\le C e^{-\rho t}$ for $i\neq j$, so
$|(\widetilde{w},R_j)|\le |(w,R_j)|+C e^{-\rho t}\|w\|_{H^1}$. Combining
\eqref{eq:B-coercive} for $h=\widetilde{w}$ with \eqref{eq:rate-energy} and
\eqref{eq:rate-mass}, we obtain
\begin{equation}\label{eq:rate-coercive}
 \|\widetilde w(t)\|_{H^1}
 \le C\bigl(e^{-\rho t/2} M_w(t)
       +e^{-\beta_0t/2}M_w(t)^{1/2}+e^{-\beta_0t}\bigr).
\end{equation}

\smallskip
\noindent\emph{Translation parameters and closure.}
Take $\phi_j=R_j'$ in \eqref{eq:projections}. By self-adjointness,
$(R_j',L_{c_j}R_j'')=0$, and the contribution of $R_i'$ for
$i\ne j$ is exponentially small. Thus
\[
 \left|\frac{d}{dt}(w,R_j')\right|
 \le C\bigl(\|\widetilde w\|_{H^1}
             +e^{-\rho t}M_w(t)+e^{-\beta_0t}\bigr).
\]
Denote the expression in parentheses in \eqref{eq:rate-coercive}
by $B_w(t)$. Since $\eta<\beta_0$, we have
$B_w(\tau)\le e^{-\eta(\tau-t)}B_w(t)$ for $\tau\ge t$.
Integration gives $|(w,R_j')|\le CB_w(t)$ and hence
$\|w(t)\|_{H^1}\le CB_w(t)$. Taking the weighted supremum yields
$M_w(t)\le CB_w(t)$. For large $t$, Young's inequality now gives
$M_w(t)\le Ce^{-\beta_0t}$. Increasing the constant on bounded
time intervals completes the proof.
\end{proof}

\section{Finite expansion near the fast soliton}\label{sec:fast}
We construct an approximate outgoing 2-soliton $V$ with
$\Delta_1=\Delta_2=0$. To obtain the weights in
Section~\ref{sec:incoming-weight}, we need an error of order
$e^{-\beta t}$ for every $\beta<1-c$. This determines the number
of terms to retain in the expansion.

In the fast frame $y=x-t$, write $s=\sqrt c$, $q=\gamma_c^{\mathrm I}$
and $\sigma_c=s(1-c)$ as in \eqref{eq:parameters}--\eqref{eq:roots}.
Set
\[
 \gamma_c^*=\min(q,s),\qquad
 \kappa_c=(10c)^{1/3},\qquad n_c=\lceil 1/s\rceil-1,
\]
so that $n_cs<1\le(n_c+1)s$. By \eqref{eq:Q}, the slow
soliton can be written as
\begin{equation}\label{eq:G-def}
 Q_c(z)=G(e^{-\sqrt{c}\,z}),\qquad
 G(v):=\kappa_c v(1+v^3)^{-\frac{2}{3}}.
\end{equation}
In particular, $Q_c(y+(1-c)t)=G(e^{-\sigma_c t}e^{-\sqrt{c}\,y})$. Below,
$[\zeta^n]$ denotes the coefficient of $\zeta^n$ in the Taylor expansion
at $\zeta=0$.

\begin{lemma}\label{lem:fast}
There exist smooth real profiles $A_1,\ldots,A_{n_c}$ with
$A_1=4\kappa_c A_c$ (where $A_c$ solves \eqref{eq:intro-Ac}) such that,
for every $1\le n\le n_c$, every integer $j\ge 0$, and every
$0<\varepsilon<\gamma_c^*$,
\begin{equation}\label{eq:An-decay}
 \begin{aligned}
  |\partial_y^j A_n(y)| &\le C_{n,j}e^{(1-n\sqrt{c})y}
  && (y\le 0),\\
  |\partial_y^j A_n(y)| &\le C_{n,j,\varepsilon}e^{-(\gamma_c^*-\varepsilon)y}
  && (y\ge 0).
 \end{aligned}
\end{equation}
Let $\chi\in C^\infty(\R)$ satisfy $\chi\equiv 0$ on $(-\infty,0]$ and
$\chi\equiv 1$ on $[1,+\infty)$, and set $y=x-t$. Define
\begin{equation}\label{eq:V-def}
 V(t,x):=Q(y)+Q_c\bigl(y+(1-c)t\bigr)
 +\chi\bigl(y+(1-c)t\bigr)\sum_{n=1}^{n_c}e^{-n\sigma_c t}A_n(y).
\end{equation}
Then, for every integer $m\ge 0$ and every $\beta<1-c$, there exists
$C_{m,\beta}>0$ such that the following estimates hold for all $t\ge 1$.
\begin{enumerate}
\item[(i)] The error term $E(V)=\partial_t V+\partial_x(\partial_x^2 V+V^4)$
satisfies
\[
 \|E(V)(t)\|_{H^m}\le C_{m,\beta}e^{-\beta t}.
\]
\item[(ii)] For the outgoing 2-soliton $u(t)$ satisfying \eqref{eq:norm-plus},
we have
\[
 \|u(t)-V(t)\|_{H^m}\le C_{m,\beta}e^{-\beta t}.
\]
\end{enumerate}
\end{lemma}

\begin{proof}
Write $\zeta=e^{-\sigma_c t}$ and
$U_{<n}=\sum_{j=1}^{n-1}\zeta^j A_j$. In the region where
the cutoff is one, equating the coefficients of $\zeta^n$ in
$E(V)$ gives the successive equations
\begin{align}
 (L A_n)'+n\sigma_c A_n &= P_n', \label{eq:fastrec}\\
 P_n(y) &= [\zeta^n]\Bigl\{\bigl(Q(y)+G(\zeta e^{-\sqrt{c}\,y})
          +U_{<n}(\zeta,y)\bigr)^4 \nonumber\\
        &\qquad\qquad -G(\zeta e^{-\sqrt{c}\,y})^4-Q(y)^4\Bigr\}.\nonumber
\end{align}
Indeed, the terms linear in $A_n$ contribute
$-\zeta^n((LA_n)'+n\sigma_c A_n)$, and the slow soliton solves
\eqref{eq:gkdv} exactly. In particular,
$P_1=4\kappa_c Q^3e^{-sy}$ and $A_1=4\kappa_c A_c$.

Suppose \eqref{eq:An-decay} holds up to order $n-1$. Every
monomial in $P_n$ contains $Q$ or some $A_j$ with $j<n$. On
$y\le0$, multiplying by $e^{nsy}$ replaces each $A_j$ by
$e^{jsy}A_j$ and each coefficient from $G$ by a constant. Thus
$P_n=O(e^{(1-ns)y})$ there. On $y\ge0$ all four factors decay
at least as $e^{-(\gamma_c^*-\varepsilon/4)y}$, giving
$P_n=O(e^{-(4\gamma_c^*-\varepsilon)y})$. Both bounds hold
after any number of derivatives. In particular $P_n'\in H^m$
for all $m\ge0$. By
\cite[Section~4, Claim~2(a)]{MM} (see also \cite{PW}), for every
$\lambda>0$ and $F\in L^2(\R)$, the equation $(LA)'+\lambda A=F$ admits a
unique solution $A\in H^3(\R)$. Applying this to \eqref{eq:fastrec} and
bootstrapping regularity yields $A_n\in\bigcap_{m\ge 1}H^m(\R)$.

To prove \eqref{eq:An-decay}, rewrite \eqref{eq:fastrec} as
$(-\partial_y^3+\partial_y+n\sigma_c)A_n=P_n'+4(Q^3 A_n)'$. The
characteristic equation $z^3-z=n\sigma_c$ has a unique positive root
$z_+>1$, while the other two roots have real part at most $-\gamma_c^*$.
Indeed, as $\lambda$ increases from $\sigma_c$ to $n\sigma_c$, the root
nearest to zero moves to the left until the double root
$-1/\sqrt3$ at $\lambda=2/(3\sqrt3)$. Beyond this value the
complex conjugate roots have real part
$-z_+/2<-1/\sqrt3\le-\gamma_c^*$.

The Green kernel is therefore a multiple of $e^{z_+y}$ on $y<0$
and is bounded by $C(1+y)e^{-\gamma_c^*y}$ on $y>0$, including
the double root. Since $(Q^3 A_n)'=O(e^{-3|y|})$ with all
derivatives, convolution gives \eqref{eq:An-decay}, using
$1-ns<z_+$ on the left and $\min(4\gamma_c^*,3)>\gamma_c^*$
on the right.

For $n=1$ the same kernel gives more precise asymptotics.
Indeed,
\[
 (-\partial_y^3+\partial_y+\sigma_c)A_c
   =\bigl(Q^3(e^{-sy}+4A_c)\bigr)'.
\]
The right-hand side is $O(e^{(3-s)y})$ at $-\infty$ and
$O(e^{-3y})$ at $+\infty$, with all derivatives. Since
$3-s>s+q=z_+$, we obtain
\begin{equation}\label{eq:Ac-left}
 \partial_y^j A_c(y)=O(e^{(s+q)y})\quad(y\to-\infty,\ j\ge0).
\end{equation}
At $+\infty$ the two decaying modes are $e^{-qy},e^{-sy}$
when $q\ne s$ and $e^{-sy},ye^{-sy}$ when $q=s$. This gives
\eqref{eq:tail-A}, also after one or two derivatives.

We turn to the error in (i). Put $\ell=(1-c)t$ and $z=y+\ell$,
and take $\ell\ge1$. On $z\le1$ the difference $V-Q_c(z)$ is
$O(e^y)$ with all its derivatives. Indeed, where the corrections
are present, $z\ge0$ and $\zeta^n A_n(y)=O(e^y e^{-nsz})$.
Thus $E(V)=O(e^y)$ there, since $Q_c(z)$ is an exact solution.

On $z\ge1$ the cutoff is one. By \eqref{eq:fastrec}, $E(V)$
is the spatial derivative of the Taylor remainder past degree
$n_c$ in $V^4-Q_c(z)^4$. For $y\le0$ expand in
$\xi=e^{-sz}=\zeta e^{-sy}$, writing
\[
 V^4-Q_c(z)^4
 =\left(Q+G(\xi)+\sum_{n=1}^{n_c}\xi^n e^{nsy}A_n\right)^4-G(\xi)^4.
\]
Every term contains $Q$ or $e^{nsy}A_n$, so all partial
derivatives in $y,\xi$ are $O(e^y)$ for $0\le\xi\le1$.
The spatial derivative $\partial_y-s\xi\partial_\xi$ preserves
the order of the remainder. Hence for $j\ge0$,
\[
 |\partial_x^j E(V)|\le C_j e^y\xi^{n_c+1}
 =C_j e^{-\ell}e^{-((n_c+1)s-1)z}\le C_j e^{-\ell}.
\]
For $y\ge0$ expand directly in $\zeta$. By \eqref{eq:An-decay}
the corresponding bound is $C_j\zeta^{n_c+1}e^{-\gamma_c^*y/2}
\le C_j e^{-\ell}e^{-\gamma_c^*y/2}$. The middle interval
$1-\ell\le y\le0$ has length at most $\ell$, so
\[
 \|E(V)(t)\|_{H^m}\le C_m(1+\ell)^{1/2}e^{-\ell}.
\]
This proves (i), including the case $(n_c+1)s=1$, after
increasing the constant on the bounded interval where $\ell<1$.

By \eqref{eq:An-decay}, the correction in \eqref{eq:V-def} and
its time derivative are $O(e^{-\sigma_c t})$ in every $H^k$.
Lemma~\ref{lem:transfer} and (i) now give (ii) in $H^1$ at any
rate $\beta'<1-c$. For $m>1$, take $\beta<\beta'<1-c$ with
$\beta'>0$ and interpolate with the uniform $H^k$ bound from
\eqref{eq:exp-conv} and \eqref{eq:V-def}, choosing $k>m$ so
large that $\beta'(k-m)/(k-1)>\beta$.
\end{proof}

We record a direct consequence of Lemma~\ref{lem:fast} on the right half-line
when an arbitrary shifted slow soliton is subtracted instead of the
outgoing one. Denote the Taylor coefficients of $G$ in \eqref{eq:G-def} by
$G_n:=[v^n]G(v)$ (in particular, $G_1=\kappa_c$).

\begin{corollary}\label{cor:rightlocal}
Fix $\Delta_-\in\R$. In the fast frame $y=x-t$, set
\begin{align}
 H(t,y) &:= u(t,t+y)-Q(y)-Q_c\bigl(y+(1-c)t-\Delta_-\bigr), \label{eq:H-def}\\
 H_n(y) &:= A_n(y)+G_n\bigl(1-e^{n\sqrt{c}\,\Delta_-}\bigr)e^{-n\sqrt{c}\,y}
            \qquad (1\le n\le n_c). \label{eq:Hn-def}
\end{align}
Then, for every integer $m\ge 0$ and every $\beta<1-c$,
\begin{equation}\label{eq:rightlocalexp}
 \left\|H(t)-\sum_{n=1}^{n_c}e^{-n\sigma_c t}H_n\right\|_{H^m(y>0)}
 \le C_{m,\beta}e^{-\beta t}
\end{equation}
for all sufficiently large $t$, and the same estimate holds on every fixed
bounded interval of $y\in\R$. Moreover, for each $1\le n\le n_c$, $j\ge 0$,
and $0<\varepsilon<\gamma_c^*$, we have
$|\partial_y^j H_n(y)|\le C_{n,j,\varepsilon}e^{-(\gamma_c^*-\varepsilon)y}$
on $y\ge 0$.
\end{corollary}

\begin{proof}
On any half-line $y\ge y_0$ the cutoff in \eqref{eq:V-def}
equals one for large $t$. Replace the outgoing slow soliton there
by the shifted one and expand
$G(\zeta e^{-sy})-G(\zeta e^{s\Delta_--sy})$ in powers of
$\zeta=e^{-\sigma_c t}$. The coefficient of $\zeta^n$ is
$H_n-A_n$,
and the remainder is $O(\zeta^{n_c+1}e^{-(n_c+1)sy})$ with all
spatial derivatives. Since $(n_c+1)\sigma_c\ge1-c$,
Lemma~\ref{lem:fast}(ii) gives \eqref{eq:rightlocalexp}.
The decay follows from \eqref{eq:An-decay}.
\end{proof}

\section{Exponentially weighted estimates for a pure 2-soliton}\label{sec:incoming-weight}

In this section and the next we assume \eqref{eq:norm-plus}
and \eqref{eq:norm-minus}. In the slow frame $z=x-ct$, write
\[
 u_c(t,z)=u(t,ct+z),\qquad S_-(z)=Q_c(z-\Delta_-),\qquad
 h=u_c-S_-.
\]
We use $X_a=L^2(\R,e^{2az}\,dz)$, with the same notation in
the fast frame $y=x-t$. The following estimate uses a localized
mass identity as in \cite{LM05,MM}, applied to the difference $h$.

\begin{lemma}\label{lem:full-incoming-weight}
For every $0<a<1$ there exists $C_a>0$ such that
\begin{equation}\label{eq:full-incoming-weight}
 \|h(t)\|_{X_a}\le C_a e^{a(1-c)t}\qquad(t\in\R).
\end{equation}
Equivalently, $u(t,t+y)-Q_c(y+(1-c)t-\Delta_-)$ is uniformly
bounded in $X_a$ in the fast frame.
\end{lemma}

\begin{proof}
Put $k=1-c$ and fix $ak<\beta<k$. We first use the ingoing
asymptotics to estimate $h$ up to a fixed distance to the right
of both solitons. Applying Lemma~\ref{lem:fast} to the reflected and translated
solution, we obtain for $t$ sufficiently negative
\begin{equation}\label{eq:ingoing-split}
 h=B+r,\qquad |B(t,z)|\le C\min(1,e^{kt-z}),\qquad
 \|r(t)\|_{H^1}\le Ce^{\beta t}.
\end{equation}
Indeed, $B$ consists of the fast soliton $Q(z-kt-\Delta_1^-)$
and the reflected corrections. Up to constant factors the latter
are
\[
 \chi(\Delta_--z)e^{n\sigma_c t}A_n(kt+\Delta_1^--z).
\]
They are bounded and supported on $z\le\Delta_-$. Since
$|A_n(y)|\le Ce^{(1-n\sqrt c)y}$ on the whole line by
\eqref{eq:An-decay}, each is bounded there by
$Ce^{kt-z}e^{n\sqrt c\,z}\le Ce^{kt-z}$. This proves
\eqref{eq:ingoing-split}. In particular, changing variables from
$z$ to $z-kt$ gives $\|B(t)\|_{X_a}\le Ce^{akt}$ since $0<a<1$.

Let $t_+=\max(t,0)$. For each fixed $R>0$ we have
\begin{equation}\label{eq:interior-mass}
 \int_{z\le kt_++R} e^{2az}h^2(t,z)\,dz\le C_R e^{2akt}
 \qquad(t\in\R).
\end{equation}
For large negative $t$ this follows from \eqref{eq:ingoing-split}
and $\beta>ak$, since $z\le R$. For the remaining times it
follows from the uniform $L^2$ bound on $h$.

To control the integral farther to the right, write
\[
 h_t+h_{zzz}-c h_z+(Ph)_z=0,\qquad
 P=u_c^3+u_c^2 S_-+u_c S_-^2+S_-^3.
\]
By \eqref{eq:exp-conv} in $H^2$ at both ends of the time axis,
and continuity in $H^2$ on compact time intervals,
\begin{equation}\label{eq:small-exterior}
 \sup_{t\in\R,\,z>kt_++R}(|P|+|P_z|)\longrightarrow0
 \qquad(R\to\infty).
\end{equation}
For $M>0$ set
\[
 W_M(z)=\frac{e^{2az}}{1+e^{2a(z-M)}},\qquad
 \psi=(W_M')^{1/2},\qquad I_M(t)=\int W_M h^2.
\]
We have $0<W_M'\le2aW_M$. Since $\psi$ is a multiple of
$1/\cosh(a(z-M))$, we have $2(\psi')^2-\psi\psi''=a^2W_M'$.
Multiplying the equation by $2W_Mh$ and completing the square
in $-3\int W_M'h_z^2+\int W_M'''h^2$ gives
\[
 I_M'=-3\int |(\psi h)_z|^2+(a^2-c)\int W_M'h^2
        +\int(W_M'P-W_MP_z)h^2.
\]
Since $a^3-ca<ak$, we may choose
$2\max(0,a^3-ca)<\lambda<2ak$. By \eqref{eq:small-exterior}
the last integral over $z>kt_++R$ is bounded by
$(\lambda-2\max(0,a^3-ca))I_M$ for $R$ large. On the complement
we use \eqref{eq:interior-mass}. Thus, uniformly in $M$,
\[
 I_M'(t)\le\lambda I_M(t)+C_R e^{2akt}.
\]
For each fixed $M$, \eqref{eq:ingoing-split} and $W_M\le e^{2aM}$
give $I_M(t)=O_M(e^{2akt})$ as $t\to-\infty$. In particular
$e^{-\lambda t}I_M(t)\to0$ there. Integrating from $-\infty$
yields $I_M(t)\le C_R e^{2akt}/(2ak-\lambda)$. Now
\eqref{eq:full-incoming-weight} follows by monotone convergence.
\end{proof}

\section{Vanishing of the first interaction coefficient}\label{sec:exterior}

We now use Lemma~\ref{lem:full-incoming-weight} to isolate the
first interaction term in the outgoing expansion. Write
$s=\sqrt c$, $q=\gamma_c^{\mathrm I}$, $\zeta=e^{-\sigma_c t}$,
and fix
\begin{equation}\label{eq:beta-exterior}
 \max\{n_c\sigma_c,q\}<\beta<1-c.
\end{equation}
This is possible since $n_cs<1$ and $1-c=q(s+q)>q$.
In particular $\omega(\lambda)<\beta$ for $0<\lambda\le q$.

\subsection{The equation to the right of the fast soliton}

In the frame $y=x-t$ let
\[
 S=Q_c(y+(1-c)t-\Delta_-),\qquad v=u(t,t+y)-Q(y),\qquad
 U=\chi H=\chi(v-S),
\]
where $\chi$ and $H$ are as in \eqref{eq:V-def} and
\eqref{eq:H-def}. Since $Q\in X_a$ for $0<a<1$,
Lemma~\ref{lem:full-incoming-weight} gives
\begin{equation}\label{eq:future-weight}
 \sup_{t\in\R}\|U(t)\|_{X_a}<\infty\qquad(0<a<1).
\end{equation}
Moreover, $U$ is continuous in $X_a$ by $L^2$ continuity and
interpolation with \eqref{eq:future-weight} at any larger
weight below one. Let $\mathcal A=\partial_y-\partial_y^3$. Factoring
$v^4-S^4=K(v-S)$, we obtain
\begin{equation}\label{new-cut}
 \begin{aligned}
 U_t&=\mathcal A U+J-\partial_y(KU),\\
 K&=v^3+v^2S+vS^2+S^3,\\
 J&=-[\mathcal A,\chi]H+\chi'(v^4-S^4)
      -\chi\partial_y\bigl((Q+v)^4-Q^4-v^4\bigr).
 \end{aligned}
\end{equation}
The first two terms of $J$ are supported on $[0,1]$. Every
monomial in the last term contains $Q$ or $Q'$, both of which
belong to $X_a$ for $0<a<1$. By Corollary~\ref{cor:rightlocal}
and \eqref{eq:G-def}, $v$ and $S$ have expansions through degree
$n_c$ with error $O(e^{-\beta t})$ in $W^{2,\infty}(y>0)$.
Since $[\mathcal A,\chi]$ has order two, we obtain
\begin{equation}\label{eq:JK-expansion}
 J=\sum_{j=1}^{n_c}\zeta^j J_j+O_{X_a}(e^{-\beta t}),\qquad
 K=\sum_{j=3}^{n_c}\zeta^j K_j+O_{L^\infty(y>0)}(e^{-\beta t}).
\end{equation}
Here $J_j\in X_a$ and $K_j\in L^\infty(y>0)$. In particular,
$K=O_{L^\infty(y>0)}(\zeta^3)$ since both $v$ and $S$ are
$O(\zeta)$ there. All empty sums are understood to be zero.

To keep only the coefficient of $\zeta$, let $Tf(t)=f(t+1)$ and set
\begin{equation}\label{eq:time-translation}
 \Pi(T)=\prod_{j=2}^{n_c}
       \frac{T-e^{-j\sigma_c}}{e^{-\sigma_c}-e^{-j\sigma_c}}.
\end{equation}
For $n_c=1$ this is the identity. Since $T\zeta^j=e^{-j\sigma_c}\zeta^j$,
we have $\Pi(T)\zeta=\zeta$ and $\Pi(T)\zeta^j=0$ for
$2\le j\le n_c$. Hence
\begin{equation}\label{eq:leading-time}
 \Pi(T)U=\zeta\chi H_1+O_{L^2}(e^{-\beta t}),\qquad
 \Pi(T)J=\zeta J_1+O_{X_a}(e^{-\beta t}).
\end{equation}
The first estimate is unweighted. To take the spatial Laplace
transform up to $q$, we need a weighted estimate only for the
remaining source $\Pi(T)(KU)$.

\begin{lemma}\label{lem:exterior-expansion}
For every $0<a<1$ and $0<\rho<\min\{\beta,\omega(a)+3\sigma_c\}$,
\begin{equation}\label{eq:source-expansion}
 \|\Pi(T)(KU)(t)\|_{X_a}\le C_{a,\rho} e^{-\rho t}\qquad(t\ge0).
\end{equation}
\end{lemma}

\begin{proof}
Fix $a$. Suppose that for some $0\le r<\beta$ we have
\[
 U(t)=\sum_{j\sigma_c<r}\zeta^j U_j
        +O_{X_a}(e^{-rt}),\qquad U_j\in X_a,
\]
where the sum starts at $j=1$. For $r=0$ this is just
\eqref{eq:future-weight}. Each $U_j$ vanishes on $y<0$, as is
seen by comparing successive powers of $\zeta$ there. Multiplying by $K$ in \eqref{eq:JK-expansion} gives an
expansion of the same form for $KU$, with $r$ replaced by
\[
 d=\min(\beta,r+3\sigma_c).
\]
Indeed, the error in $U$ is multiplied by $K=O(\zeta^3)$ on
$y>0$, and the error in $K$ multiplies a bounded function in
$X_a$. Every term retained in $KU$ has degree at least four.

We claim that the expansion of $U$ now holds with $r$ replaced
by any $0<r'<\min(d,\omega(a))$. In $X_a$ the Fourier multiplier of
$e^{\tau\mathcal A}$ after conjugation by $e^{ay}$ has modulus
$e^{-(\omega(a)+3a\xi^2)\tau}$. Thus for $\tau>0$,
\begin{equation}\label{eq:weighted-airy}
 \|e^{\tau\mathcal A}(f-\partial_y g)\|_{X_a}
 \le C_a e^{-\omega(a)\tau}
       \bigl(\|f\|_{X_a}+(1+\tau^{-1/2})\|g\|_{X_a}\bigr).
\end{equation}
Since $U$, $J$ and $KU$ are continuous in $X_a$ by
\eqref{eq:future-weight}, \eqref{new-cut} and the regularity of
$u$, we may apply Duhamel's formula to the conjugated equation.
Indeed, we can first restrict the Fourier transform to bounded
frequency intervals and use \eqref{eq:weighted-airy} to pass to
the limit.

Retain the terms of $J,KU$ with $j\sigma_c<r'$. Since
$r'<\omega(a)$, \eqref{eq:weighted-airy} bounds the initial
term and the two remainders by $O_{X_a}(e^{-r't})$.
For each pair of coefficients $J_j,G_j$ of $J,KU$ with
$j\sigma_c<r'$, the contribution is
\[
 \zeta^j\int_0^t e^{j\sigma_c\tau}e^{\tau\mathcal A}
        (J_j-\partial_y G_j)\,d\tau .
\]
Extending the integral to infinity costs $O_{X_a}(e^{-\omega(a)t})$
for $t\ge1$ since $j\sigma_c<\omega(a)$. This proves the claim.

We can thus reach every $r<\min(\beta,\omega(a))$ in finitely
many steps of size at most $\sigma_c$. Given $\rho$ as in the
statement, choose such an $r$ with
$r+3\sigma_c>\rho$. The expansion of $KU$ then has error
$O_{X_a}(e^{-\rho t})$ after retaining $j\sigma_c<\rho$.
Every retained term has $4\le j\le n_c$ since
$\rho<\beta<(n_c+1)\sigma_c$. Applying $\Pi(T)$ proves
\eqref{eq:source-expansion}.
\end{proof}

\subsection{The first interaction in the spatial Laplace transform}

\begin{proposition}\label{prop:purity-coefficient}
If $u$ satisfies \eqref{eq:norm-plus} and \eqref{eq:norm-minus},
then $a_c^{\mathrm I}=0$.
\end{proposition}

\begin{proof}
By \eqref{eq:Hn-def}, the first coefficients of $v$ and $H$ are
\begin{equation}\label{eq:H1-Phic}
 v_1=\kappa_c(e^{-sy}+4A_c),\qquad
 H_1=4\kappa_c A_c+\kappa_c(1-e^{s\Delta_-})e^{-sy}.
\end{equation}
Since $(\mathcal A+\sigma_c)e^{-sy}=0$, \eqref{eq:intro-Ac}
gives $(\mathcal A+\sigma_c)H_1=(4Q^3v_1)'$. Thus,
by \eqref{new-cut},
\[
 J_1=-[\mathcal A,\chi]H_1-\chi(4Q^3v_1)'
    =-(\mathcal A+\sigma_c)(\chi H_1).
\]
Thus the remainder $R=\Pi(T)U-\zeta\chi H_1$ solves
\begin{equation}\label{eq:filtered-remainder}
 R_t=\mathcal A R+E-\partial_y G,\qquad
 E=\Pi(T)J-\zeta J_1,\qquad G=\Pi(T)(KU).
\end{equation}

For $f\in X_a$ supported on $[0,\infty)$, its spatial Laplace
transform is holomorphic for $\re\lambda<a$ and satisfies
\[
 \widehat f(\lambda)=\int_0^\infty e^{\lambda y}f(y)\,dy,\qquad
 |\widehat f(\lambda)|\le\frac{\|f\|_{X_a}}{\sqrt{2(a-\re\lambda)}}.
\]
For any fixed $0<a_0<\min(s,q)$, \eqref{eq:future-weight} and
\eqref{eq:tail-A} give a uniform $X_{a_0}$ bound for $R$.
By \eqref{eq:leading-time} and interpolation,
$\|R(t)\|_{X_{a_0/2}}\le Ce^{-\beta t/2}$. Hence, for small
positive $\lambda$,
\[
 (\partial_t+\omega(\lambda))\widehat R
      =\widehat E+\lambda\widehat G,\qquad
 \lim_{t\to\infty}e^{\omega(\lambda)t}\widehat R(t,\lambda)=0 .
\]
The identity follows by testing \eqref{eq:filtered-remainder}
against smooth truncations of $e^{\lambda y}$ and using the
weighted bounds to pass to the limit. Integration gives
\begin{equation}\label{eq:local-continuation}
 \widehat{\chi H_1}(\lambda)
 =\widehat{\Pi(T)U}(0,\lambda)
    +\int_0^\infty e^{\omega(\lambda)t}
      \bigl(\widehat E(t,\lambda)+\lambda\widehat G(t,\lambda)\bigr)\,dt .
\end{equation}

The right-hand side is holomorphic in a neighborhood of $(0,q]$.
Indeed, the first term is holomorphic for $\re\lambda<1$ by
\eqref{eq:future-weight}. Given $\lambda_0\in(0,q]$, choose
$a\in(\lambda_0,1)$ close enough to $\lambda_0$ that
\[
 \omega(\lambda_0)<\rho<\min\{\beta,\omega(a)+3\sigma_c\}
\]
for some $\rho$, using \eqref{eq:beta-exterior}. By
\eqref{eq:leading-time} and Lemma~\ref{lem:exterior-expansion},
$\|E(t)\|_{X_a}+\|G(t)\|_{X_a}\le Ce^{-\rho t}$. Thus the
integral converges locally uniformly for $\re\lambda<a$ and
$\re\omega(\lambda)<\rho$, in particular near $\lambda_0$.

On the other hand, by \eqref{eq:tail-A} and \eqref{eq:H1-Phic}
the left-hand side of \eqref{eq:local-continuation} extends
meromorphically to $\re\lambda<2$. Its principal part at $q$ is
\[
 \begin{cases}
  \displaystyle\frac{4\kappa_c a_c^{\mathrm I}}{q-\lambda},
       & q\ne s,\\[7pt]
  \displaystyle\frac{4\kappa_c a_c^{\mathrm I}}{(q-\lambda)^2}
   +\frac{\kappa_c(4a_c^{\mathrm{II}}+1-e^{s\Delta_-})}{q-\lambda},
       & q=s .
 \end{cases}
\]
The cutoff changes the transform of each explicit mode by an
entire function. By the identity theorem, the possible pole at
$q$ is removable, even if $s$ lies between $0$ and $q$.
Hence $a_c^{\mathrm I}=0$ in both cases.
\end{proof}

\begin{remark}
If $q=js$ for an integer $j>1$, a term of the form
$\zeta^j e^{-jsy}$ has the same spatial decay as $\zeta e^{-qy}$.
Since $js=q<1$, we have $j\le n_c$. Thus \eqref{eq:time-translation}
removes any such term before the spatial transform is taken.
\end{remark}

\section{Proof of Theorem~\ref{thm:main}}\label{sec:nonvanishing}

To rule out the vanishing of $a_c^{\mathrm I}$ in
Proposition~\ref{prop:purity-coefficient}, set
$\Phi_c(y)=e^{-sy}+4A_c(y)$. By \eqref{eq:intro-Ac} and
$\omega(s)=\sigma_c$, we have
\begin{equation}\label{eq:spectral-hom}
 (L\Phi_c)'+\sigma_c\Phi_c=0,\qquad
 \Phi_c-e^{-sy}\in H^3(\R).
\end{equation}

\begin{proposition}\label{prop:spectral-nonzero}
For every $c\in(0,1)$, we have $a_c^{\mathrm{I}}\neq 0$.
\end{proposition}

\begin{proof}
\noindent\emph{Reduction to $1/3\le c<1$.}
For $c\ne1/3$ let $\widetilde c=q^2$. Since
$s^2+sq+q^2=1$, the map $c\mapsto\widetilde c$ interchanges
$s$ and $q$, preserves $\sigma_c$, and maps $(0,1/3)$ onto
$(1/3,1)$. We claim that
\begin{equation}\label{eq:reciprocity}
 (1-q^2)(1-3q^2)a_c^{\mathrm I}
 =(1-s^2)(1-3s^2)a_{\widetilde c}^{\mathrm I}.
\end{equation}

Let $F(y)=\Phi_c(y)$ and $G(y)=\Phi_{\widetilde c}(-y)$.
By evenness of $Q$, $(LF)'=-\sigma_c F$ and $(LG)'=\sigma_c G$.
Thus
\[
 \mathcal B(y)=(LF)(LG)-\sigma_c(FG'-F'G)
\]
is constant, since $G LF-F LG=FG''-F''G$.
At $+\infty$, \eqref{eq:tail-A} and \eqref{eq:Ac-left} give
\[
 \begin{aligned}
 F(y)&=(1+4a_c^{\mathrm{II}})e^{-sy}
          +4a_c^{\mathrm I}e^{-qy}+O(e^{-2y}),\\
 G(y)&=e^{qy}+O(e^{-(s+q)y}).
 \end{aligned}
\]
These estimates hold through two derivatives. Since $Q^3=O(e^{-3y})$,
the terms involving $Q^3$ tend to zero. The coefficient of
$e^{(q-s)y}$ in $\mathcal B$ vanishes since
$(1-s^2)(1-q^2)=\sigma_c(s+q)$. Thus
\[
 \mathcal B(+\infty)
 =4a_c^{\mathrm I}\big((1-q^2)^2-2q\sigma_c\big)
 =4a_c^{\mathrm I}(1-q^2)(1-3q^2).
\]
Reflection interchanges $s$ and $q$, giving
$\mathcal B(-\infty)=4a_{\widetilde c}^{\mathrm I}(1-s^2)(1-3s^2)$.
This proves \eqref{eq:reciprocity}. Both prefactors are nonzero
when $s\ne q$, which gives the reduction.

\smallskip
\noindent\emph{Asymptotic behavior at $\pm\infty$.}
Assume $1/3\le c<1$ and $a_c^{\mathrm I}=0$. Set
\[
 v(y)=\frac{e^{sy}L\Phi_c(y)}{1-s^2},\qquad
 a=\frac{s-q}{3},\qquad b=\frac{2s+q}{3}.
\]
We have $0\le3a<s<3b<3$, $a+b=s$ and $9ab=3s^2-1$.
By \eqref{eq:spectral-hom}, $v'=s(v-e^{sy}\Phi_c)$. Substituting
$\Phi_c=e^{-sy}(v-v'/s)$ into the definition of $v$ gives
\begin{equation}\label{eq:profile-factors}
 (\partial_y-3a)(\partial_y-3b)v'=4Q^3(sv-v').
\end{equation}
At $-\infty$, \eqref{eq:Ac-left} gives
$e^{sy}\Phi_c=1+O(e^{(2s+q)y})$. Since $Q^3=O(e^{3y})$
and $2s+q=3b<3$, the definition of $v$ gives
\begin{equation}\label{eq:profile-left}
 v(y)=1+O(e^{3by}),\qquad v'(y)=O(e^{3by})\qquad(y\to-\infty).
\end{equation}

At $+\infty$, $a_c^{\mathrm I}=0$ excludes $e^{-qy}$ if $q<s$
and $ye^{-sy}$ if $q=s$. By \eqref{eq:tail-A} and the corresponding
estimates for the first two derivatives,
\begin{equation}\label{eq:profile-right}
 (v,v',v'')(y)\longrightarrow(d,0,0),\qquad
 d=1+4a_c^{\mathrm{II}}.
\end{equation}
The limit in \eqref{eq:profile-right} determines the solution
of \eqref{eq:profile-factors} uniquely. Indeed, let $w$ be the
difference of two such solutions
and set $K(y)=\sup_{t\ge y}(|w(t)|+|w'(t)|)$. Integrating from
$+\infty$ gives
\[
 (\partial_y-3b)w'(y)
 =-4\int_y^\infty e^{3a(y-t)}Q^3(t)(sw-w')(t)\,dt .
\]
Since $a,b\ge0$ and $Q^3(t)=O(e^{-3t})$ at $+\infty$, two
further integrations give $K(y)\le Ce^{-3y}K(y)$ for $y\ge0$.
Thus $w$ vanishes for large $y$, hence everywhere by uniqueness
for the initial value problem. In particular, $d\ne0$ since
$v(-\infty)=1$.

\smallskip
\noindent\emph{Series expansion at $+\infty$.}
Put $z=(1+e^{3y})^{-1}$ and $\theta=z(1-z)\partial_z$.
Since $\partial_y=-3\theta$ and $4Q^3=40z(1-z)$, the equation
for $v(y)=d\,f(z)$ is
\begin{equation}\label{eq:profile-series}
 \theta(\theta+a)(\theta+b)f
 +\frac{40}{9}z(1-z)(\theta+s/3)f=0 .
\end{equation}
We seek $f(z)=1-\sum_{n\ge1}(\xi_n/n)z^n$.
Dividing by $z(1-z)$ turns the first term in
\eqref{eq:profile-series} into $\partial_z[(\theta+a)(\theta+b)f]$.
Using $\theta z^n=n(z^n-z^{n+1})$ and comparing coefficients,
we obtain, with $\xi_0=0$,
\begin{equation}\label{eq:profile-rec}
 \xi_1=\frac{40s}{3p_1},\qquad
 p_{n+1}\xi_{n+1}=\mu_n\xi_n-\nu_n\xi_{n-1}\qquad(n\ge1),
\end{equation}
where
\[
 \begin{aligned}
 p_n&=9(n+a)(n+b)=9n^2+9sn+3s^2-1,\\
 \mu_n&=9(n+1)(2n+1+s)-40-\frac{40s}{3n},\qquad
 \nu_n=9n(n+1)-40.
 \end{aligned}
\]

\smallskip
\noindent\emph{Comparison with a binomial series.}
To contradict \eqref{eq:profile-left}, it suffices to prove that
$-f'(z)\gtrsim(1-z)^{\beta-1}$ as $z\to1$ for some $\beta<b$.
We claim that $\xi_n>0$ for $n\ge1$ and
\begin{equation}\label{eq:profile-ratios}
 r_n:=\frac{\xi_{n+1}}{\xi_n}>h_n:=\frac{n-2/3}{n-\delta}
 \quad(n\ge2),\qquad \delta=\frac{2(1-s)}9 .
\end{equation}
The numerator of $h_{n-1}$ cancels the factor $3n-5$ in
$\nu_n=(3n-5)(3n+8)$. The shift $\delta$ is chosen so that
$\beta=2/3-\delta$ lies between $a$ and $b$. Indeed,
\[
 (\beta-a)(\beta-b)=-\frac{(1-s)(13s-7)}{81}<0 .
\]

Since $\xi_1>0$, we start with $r_1=14(3+s)/(3p_2)\in(0,1)$.
By \eqref{eq:profile-rec}, $p_3r_2=\mu_2-3p_2/(3+s)$, whence
\[
 p_3\left(r_2-\frac{9-s}{12}\right)
 =\frac{s(1-s)^2(5+s)}{4(3+s)}>0,\qquad
 \frac{9-s}{12}-h_2=\frac{s(1-s)}{12(8+s)}>0 .
\]
For $n\ge3$, suppose that $r_{n-1}>h_{n-1}$. Writing
$p_x=9(x+a)(x+b)$ for real $x$, we have
\[
 \frac{\nu_n}{h_{n-1}}=3(3n+8)(n-1-\delta),\qquad
 \frac{p_{n+1}-p_{1+\delta}}{n-\delta}=9(n+2+s+\delta).
\]
Thus,
\[
 \begin{aligned}
 p_{n+1}(r_n-h_n)
 &>\mu_n-\frac{\nu_n}{h_{n-1}}-p_{n+1}h_n\\
 &=-9(\beta-a)(\beta-b)
   +\frac{\beta p_{1+\delta}}{n-\delta}-\frac{40s}{3n}.
 \end{aligned}
\]
The last expression is positive. Indeed,
\[
 \begin{aligned}
 p_{1+\delta}&=10(1+s)+(1-s)+\tfrac{13}{9}(1-s)^2>10(1+s),\\
 10\beta(1+s)-\tfrac{40s}{3}&=\tfrac{20}{9}(1-s)(2-s)>0 .
 \end{aligned}
\]
This proves \eqref{eq:profile-ratios} by induction. Also, for $n\ge2$,
$\nu_n>0$ and $p_{n+1}-\mu_n+\nu_n=3s^2-1+40s/(3n)>0$.
Thus \eqref{eq:profile-rec} gives $r_n<1$ by induction. Hence
$0<\xi_n\le\xi_1$, so the series for $f$ converges for $|z|<1$
and solves \eqref{eq:profile-series}. Since $f(0)=1$, the uniqueness
proved above gives $v(y)=d\,f(z(y))$.

Finally, write $(1-z)^{\beta-1}=\sum_{j\ge0}d_jz^j$.
Since $\delta<1$, for $n\ge2$ we have
\[
 r_n>h_n=1-\frac{\beta}{n-\delta}>
 1-\frac{\beta}{n-1}=\frac{d_{n-1}}{d_{n-2}} .
\]
Since $d_0=1$, we obtain $\xi_n\ge\xi_2 d_{n-2}$ for $n\ge2$.
Summing from $n=2$ and using $v'=-3d\,z(1-z)f'(z)$ gives
\[
 -f'(z)\ge\xi_2 z(1-z)^{\beta-1},\qquad
 |v'(y)|\ge 3|d|\xi_2 z^2(1-z)^\beta .
\]
Since $d\ne0$, $\beta<b$ and $1-z\sim e^{3y}$ as $y\to-\infty$,
this contradicts \eqref{eq:profile-left}.
\end{proof}

\begin{proof}[Proof of Theorem~\ref{thm:main}]
Suppose that $u$ is also an ingoing 2-soliton. By scaling,
space-time translation and \cite[Proposition~2.2]{MM}, we obtain
\eqref{eq:norm-plus} and \eqref{eq:norm-minus} for $c=c_2/c_1$.
Proposition~\ref{prop:purity-coefficient} gives $a_c^{\mathrm I}=0$,
contrary to Proposition~\ref{prop:spectral-nonzero}. Reflection
gives the conclusion for prescribed ingoing speeds.
\end{proof}

\begin{proof}[Proof of Corollary~\ref{cor:multi}]
For $N\ge2$, after the normalization in \eqref{eq:norm-plus},
\cite[Proposition~2.2]{MM} forces $N=2$, contrary to
Theorem~\ref{thm:main}. For $N=1$, uniqueness of the ingoing
soliton \cite{Martel} gives an exact solitary wave. Its center
separates from at least one outgoing center, where the local
$L^2$ norm of $u$ must have a positive limit by \eqref{eq:thm-outgoing}.
Reflection gives the assertion with the time directions interchanged.
\end{proof}

\section*{Acknowledgments}

The authors acknowledge support from the National Natural Science Foundation
of China (Grant No.~12231008).

\section*{Declarations}

\noindent\textbf{Competing interests.}
The authors have no competing interests to declare that are relevant to
the content of this article.

\smallskip
\noindent\textbf{Data availability.}
Data sharing is not applicable to this article as no datasets were
generated or analyzed during the current study.

\smallskip
\noindent\textbf{Use of AI tools.}
The authors declare that generative AI tools were used during the
preparation of this manuscript. In particular, GPT-6.3 Astra contributed key
proof ideas in two technically demanding parts of the argument:
(i) isolating the screened first interaction mode for $c\le 1/3$ via the
time-shift filter $\Pi(T)$ combined with analytic continuation of the
exterior spatial Laplace transform in Section~\ref{sec:exterior}
(Proposition~\ref{prop:purity-coefficient}); and
(ii) establishing the nonvanishing of $a_c^{\mathrm I}$ across all
$c\in(0,1)$ in Section~\ref{sec:nonvanishing}
(Proposition~\ref{prop:spectral-nonzero}) through the bilinear
reciprocity invariant and the explicit ratio comparison for the
three-term Taylor recurrence in the variable $z=(1+e^{3y})^{-1}$.
AI tools were also used to assist in checking lengthy technical estimates
and polishing the exposition. All mathematical arguments, identities, and
estimates in the paper were independently verified line by line by the
authors, who designed the final organization and take full responsibility
for the content of this article.


\begin{thebibliography}{99}

\bibitem{Hirota}
R.~Hirota,
\doi{10.1103/PhysRevLett.27.1192}{\emph{Exact solution of the Korteweg--de Vries equation for multiple collisions of solitons}},
Phys. Rev. Lett. \textbf{27} (1971), 1192--1194.

\bibitem{KPV}
C.~E.~Kenig, G.~Ponce and L.~Vega,
\doi{10.1002/cpa.3160460405}{\emph{Well-posedness and scattering results for the generalized Korteweg--de Vries equation via the contraction principle}},
Comm. Pure Appl. Math. \textbf{46} (1993), 527--620.

\bibitem{LM05}
C.~Laurent and Y.~Martel,
\doi{10.1081/PDE-120028848}{\emph{Smoothness and exponential decay of $L^2$-compact solutions of the generalized KdV equations}},
Comm. Partial Differential Equations \textbf{29} (2005), no.~1--2, 157--171.

\bibitem{Martel}
Y.~Martel,
\doi{10.1353/ajm.2005.0033}{\emph{Asymptotic $N$-soliton-like solutions of the subcritical and critical generalized Korteweg--de Vries equations}},
Amer. J. Math. \textbf{127} (2005), 1103--1140.

\bibitem{MM11a}
Y.~Martel and F.~Merle,
\doi{10.4007/annals.2011.174.2.2}{\emph{Description of two soliton collision for the quartic gKdV equation}},
Ann. of Math. (2) \textbf{174} (2011), 757--857.

\bibitem{MM11b}
Y.~Martel and F.~Merle,
\doi{10.1007/s00222-010-0283-6}{\emph{Inelastic interaction of nearly equal solitons for the quartic gKdV equation}},
Invent. Math. \textbf{183} (2011), 563--648.

\bibitem{MM}
Y.~Martel and F.~Merle,
\doi{10.1093/imrn/rnt214}{\emph{On the nonexistence of pure multi-solitons for the quartic gKdV equation}},
Int. Math. Res. Not. IMRN \textbf{2015} (2015), no.~3, 688--739.

\bibitem{MMT}
Y.~Martel, F.~Merle and T.-P.~Tsai,
\doi{10.1007/s00220-002-0723-2}{\emph{Stability and asymptotic stability in the energy space of the sum of $N$ solitons for subcritical gKdV equations}},
Comm. Math. Phys. \textbf{231} (2002), 347--373.

\bibitem{Miura}
R.~M.~Miura,
\doi{10.1137/1018076}{\emph{The Korteweg--de Vries equation: a survey of results}},
SIAM Rev. \textbf{18} (1976), 412--459.

\bibitem{Munoz10}
C.~Mu\~noz,
\doi{10.1093/imrn/rnp204}{\emph{On the inelastic two-soliton collision for gKdV equations with general nonlinearity}},
Int. Math. Res. Not. IMRN \textbf{2010} (2010), no.~9, 1624--1719.

\bibitem{PW}
R.~L.~Pego and M.~I.~Weinstein,
\doi{10.1007/BF02101705}{\emph{Asymptotic stability of solitary waves}},
Comm. Math. Phys. \textbf{164} (1994), 305--349.

\bibitem{Weinstein}
M.~I.~Weinstein,
\doi{10.1002/cpa.3160390103}{\emph{Lyapunov stability of ground states of nonlinear dispersive evolution equations}},
Comm. Pure Appl. Math. \textbf{39} (1986), 51--67.

\end{thebibliography}
\end{document}